\documentclass[11pt,a4paper]{article}
\usepackage{amsmath,amssymb,amsthm}
\usepackage[margin=28mm]{geometry}
\newtheorem{theorem}{Theorem}
\newtheorem{lemma}{Lemma}
\newtheorem{corollary}{Corollary}
\newtheorem{linecor}{Corollary}[lemma]
\theoremstyle{remark}
\newtheorem{remark}{Remark}
\title{Small deviation probabilities and functional limit theorems\\ for reduced critical Galton--Watson processes\\ with possibly infinite variance}
\author{Ya. M. Khusanbaev\\[4pt]
\small V. I. Romanovsky Institute of Mathematics\\
\small Academy of Sciences of the Republic of Uzbekistan}
\date{}
\begin{document}
\maketitle
\begin{abstract}
We consider a critical Galton--Watson process in which the number of offspring of a particle may have infinite variance. We obtain an asymptotic formula for small deviation probabilities. We prove two functional limit theorems for reduced processes under two-sided restrictions on the population size at the final time. We determine the transition probabilities of the limiting Markov processes. Convergence is established in Skorokhod space with the $J_1$ topology. The results also cover the case of infinite variance when the index of regular variation is $\alpha=1$.
\end{abstract}



\section{Introduction}
Let $Z(n)$, $n=0,1,2,\ldots$, be a Galton--Watson branching process starting from a single particle, that is, $Z(0)=1$ almost surely. The number of offspring of each particle has the same distribution as a random variable $\xi$ with generating function
\[
f(s)=Es^\xi=\sum_{j=0}^{\infty}p_js^j,\qquad 0\leq s\leq1.
\]
Define the iterates $f_n(s)$ by
\[
f_0(s)=s,\qquad f_{n+1}(s)=f(f_n(s)).
\]
Then $Es^{Z(n)}=f_n(s)$. Throughout, the process is critical and nondegenerate, that is,
\[
f'(1)=E\xi=1,\qquad P(\xi=1)<1.
\]
Let $Q_n=P(Z(n)>0)=1-f_n(0)$. If
\[
B=\frac{f''(1)}2=\frac{\operatorname{Var}\xi}{2}\in(0,\infty),
\]
then Kolmogorov's survival probability estimate \cite{kol} gives
\[
Q_n\sim\frac1{Bn},\qquad n\to\infty.
\]
Under the same assumption, Yaglom \cite{yag} proved that for every $x\ge0$,
\[
\lim_{n\to\infty}P\left(\frac{Z(n)}{Bn}\leq x\mid Z(n)>0\right)=1-e^{-x}.
\]
These results are fundamental to the asymptotic theory of critical branching processes (see also \cite{an}).

We assume that the offspring generating function $f(s)$ has the representation
\begin{equation}\label{eq:1}
f(s)=s+(1-s)^{1+\alpha}L(1-s),
\end{equation}
where $0<\alpha\le1$ and $L(x)$ is positive and slowly varying as $x\downarrow0$. Under \eqref{eq:1}, Slack \cite{slack} proved that
\begin{equation}\label{eq:2}
\alpha nQ_n^\alpha L(Q_n)\longrightarrow1,\qquad n\to\infty,
\end{equation}
and
\begin{equation}\label{eq:3}
G_n(x):=P(Q_nZ(n)\leq x\mid Z(n)>0)\longrightarrow G(x),
\end{equation}
where $G(x)$ is an absolutely continuous distribution function with Laplace transform
\begin{equation}\label{eq:4}
g(\lambda)=\int_0^\infty e^{-\lambda x}\,dG(x)=1-\frac{\lambda}{(1+\lambda^\alpha)^{1/\alpha}},
\end{equation}
for $\lambda\ge0$. When $\alpha=1$, $G$ is the standard exponential distribution function,
\[
G(x)=1-e^{-x},\qquad x\geq0.
\]
We use $[a]$ to denote the integer part of $a$. By \eqref{eq:2} and the theory of regular variation \cite{bgt},
\begin{equation}\label{eq:5}
\lim_{n\to\infty}\frac{Q_{[tn]}}{Q_n}=t^{-1/\alpha},\qquad t>0.
\end{equation}
Thus $Q_n$ is regularly varying with index $-1/\alpha$.

For $0\le m\le n$, let $Z(m,n)$ be the number of particles in generation $m$ that have descendants in generation $n$. The process $\{Z(m,n),0\le m\le n\}$ is called the reduced process. On $\{Z(n)>0\}$,
\[
1=Z(0,n)\leq Z(1,n)\leq\cdots\leq Z(n,n)=Z(n).
\]
The study of reduced branching processes has a long history. Early contributions include that of Fleischmann and Prehn \cite{fp}, Zubkov \cite{zub}, and Fleischmann and Siegmund-Schultze \cite{fs}. In the finite-variance case, Fleischmann and Siegmund-Schultze proved a functional limit theorem for the reduced critical process conditional on survival to generation $n$. The limit is a Yule process observed at time $-\log(1-t)$, with one-dimensional generating function
\begin{equation}\label{eq:6}
\frac{(1-t)s}{1-ts},\qquad 0\leq t<1.
\end{equation}
Sagitov \cite{sag} studied reduced critical Bellman--Harris processes. Lager{\aa}s and Sagitov \cite[Theorem 2]{ls} treated a continuous-time critical Markov branching process in the boundary case $\alpha=0$. Under additional tail assumptions they proved convergence in Skorokhod space conditional on survival. In their notation, the limit is
\[
Z_0\left(-\frac{\beta}{1+\beta}\log(1-x)\right),\quad 0\le x<1,\qquad Es^{Z_0(t)}=1-(1-s)^{\exp(-t)},
\]
where $\beta>0$. We do not consider $\alpha=0$ here.

Liu and Vatutin \cite{lv} studied two restrictions on the final population size for offspring distributions with finite variance and lattice span one. In the normalization of the published paper, for $a>0$, $0\le t<1$ and $0\le s<1$,
\[
\lim_{n\to\infty}E(s^{Z([nt],n)}\mid 0<Z(n)\le aBn)=\frac{s(1-t)}{1-ts}\frac{1-e^{-(1-ts)a/(1-t)}}{1-e^{-a}}.
\]
Letting $a\to\infty$ gives \eqref{eq:6}. If $\varphi(n)\to\infty$ and $\varphi(n)=o(n)$, then for $x>0$,
\[
\lim_{n\to\infty}E(s^{Z(n-[x\varphi(n)],n)}\mid 0<Z(n)\le \varphi(n))=sBx\frac{1-e^{-(1-s)/(Bx)}}{1-s}.
\]
They also obtained limit laws for the distance to the most recent common ancestor of the particles in generation $n$.

Khusanbaev \cite[Theorem 2]{kh} extended the first setting to processes satisfying \eqref{eq:1}. In the notation of \eqref{eq:13} and \eqref{eq:14} below, the limiting generating function under the condition $0<Q_nZ(n)\le b$ is
\[
\frac1{G(b)}\sum_{j\ge1}P_{1j}(0,t)s^jG^{*j}\left(\frac b{(1-t)^{1/\alpha}}\right).
\]
Here $G^{*j}$ denotes the $j$-fold convolution of $G$. We give a direct proof of convergence of the one-dimensional distributions in Section~\ref{sec:two}.

For $0<\alpha<1$, Vatutin, Dyakonova and Khusanbaev \cite{vdk} obtained an asymptotic formula for small deviation probabilities. Their Theorem 2 states that for $x>0$ and $j\ge1$,
\[
\lim_{n\to\infty}P(Z(n-[x\varphi(n)],n)=j\mid 0<Q_{\varphi(n)}Z(n)\le1)=\frac{\alpha x\Gamma(j+\alpha)}{j!}G^{*j}(x^{-1/\alpha}).
\]
Our aim is to establish functional versions of these results under two-sided restrictions on the final population size. For $0\le a<b<\infty$, define
\begin{equation}\label{eq:7}
\mathcal H_n(a,b)=\{a<Q_nZ(n)\le b\},
\end{equation}
\begin{equation}\label{eq:8}
\mathcal H(n;a,b)=\{a<Q_{\varphi(n)}Z(n)\le b\},
\end{equation}
where $\varphi(n)$ is a sequence of positive integers such that
\begin{equation}\label{eq:9}
\varphi(n)\to\infty,\qquad\varphi(n)=o(n).
\end{equation}
Both results hold throughout $0<\alpha\le1$ without further assumptions on $L$. Our proof of the small deviation estimate also covers infinite variance when $\alpha=1$. For \eqref{eq:7}, we transfer tightness from the law conditional on survival using \eqref{eq:47}. For \eqref{eq:8}, we apply Aldous's criterion directly to the process in \eqref{eq:25}.

\section{Main results}
We now state the main results of the paper.
\begin{theorem}\label{th:small}
Assume \eqref{eq:1} and \eqref{eq:9}. For any fixed $0\le a<b<\infty$,
\begin{equation}\label{eq:10}
P(\mathcal H(n;a,b))\sim\frac{b^\alpha-a^\alpha}{\alpha\Gamma(1+\alpha)}\frac{\varphi(n)Q_n}{n},\qquad n\to\infty.
\end{equation}
\end{theorem}
\begin{remark}
For $a=0$, $b=1$ and $0<\alpha<1$, this is Theorem 1 of \cite{vdk}.
\end{remark}
\begin{corollary}
By \eqref{eq:10}, for $a\le x\le b$,
\[
\lim_{n\to\infty}P(Q_{\varphi(n)}Z(n)\le x\mid\mathcal H(n;a,b))=\frac{x^\alpha-a^\alpha}{b^\alpha-a^\alpha}.
\]
In particular, the limit law is uniform on $[a,b]$ when $\alpha=1$.
\end{corollary}
\begin{corollary}
If $0<B<\infty$, Kolmogorov's estimate reduces \eqref{eq:10} to
\begin{equation}\label{eq:12}
P(\mathcal H(n;a,b))\sim\frac{(b-a)\varphi(n)}{Bn^2}.
\end{equation}
\end{corollary}
\begin{remark}
The estimate \eqref{eq:12} agrees with the local limit theorem of Nagaev and Vakhtel \cite{nv}.
\end{remark}

For $0\le u<t<1$ and $0\le s\le1$, set
\begin{equation}\label{eq:13}
F(s;u,t)=1-\frac{(1-u)^{1/\alpha}(1-s)}{[1-t+(t-u)(1-s)^\alpha]^{1/\alpha}}.
\end{equation}
Define $P_{ij}(u,t)$ and $H_j(t;a,b)$ by
\begin{equation}\label{eq:14}
F^i(s;u,t)=\sum_{j=i}^\infty P_{ij}(u,t)s^j,\qquad i\ge1,
\end{equation}
\[
H_j(t;a,b)=G^{*j}\left(\frac b{(1-t)^{1/\alpha}}\right)-G^{*j}\left(\frac a{(1-t)^{1/\alpha}}\right).
\]
For $t=u$, set $P_{ij}(t,t)=\mathbf{1}_{\{i=j\}}$.

\begin{theorem}\label{th:bulk}
Assume \eqref{eq:1}. Fix $0\le a<b<\infty$ and $0<T<1$. Let $\gamma(n)$ be a nonnegative sequence such that
\begin{equation}\label{eq:16}
\gamma(n)=o(n),\qquad n\to\infty.
\end{equation}
Then the laws of the processes
\begin{equation}\label{eq:17}
X_n(t)=Z([nt+\gamma(n)],n),\qquad 0\le t\le T,
\end{equation}
conditional on $\mathcal H_n(a,b)$ converge weakly in $D[0,T]$ with the Skorokhod $J_1$ topology to the law of a time-inhomogeneous Markov process $X^{(a,b)}$ starting at one with nondecreasing integer-valued paths. Its transition probabilities for $0\le u<t\le T$ and $1\le i\le j$ are
\begin{equation}\label{eq:18}
P_{ij}^{(a,b)}(u,t)=P_{ij}(u,t)\frac{H_j(t;a,b)}{H_i(u;a,b)}.
\end{equation}
In particular,
\[
P(X^{(a,b)}(t)=j)=\frac{P_{1j}(0,t)H_j(t;a,b)}{G(b)-G(a)}.
\]
\end{theorem}
\begin{remark}
For $a=0$ and $\gamma(n)\equiv0$ this gives a functional version of Theorem 2 of \cite{kh}.
\end{remark}
\begin{remark}
As $b\to\infty$, $P_{ij}^{(0,b)}(u,t)\to P_{ij}(u,t)$.
\end{remark}

For the next theorem, let $0<x<y$ and $0\le s\le1$. Define
\begin{equation}\label{eq:20}
\mu_j=\frac{\Gamma(j+\alpha)}{j!},\qquad j\ge1,
\end{equation}
\begin{equation}\label{eq:21}
\Phi(s;x,y)=1-\frac{y^{1/\alpha}(1-s)}{[x+(y-x)(1-s)^\alpha]^{1/\alpha}},
\end{equation}
\begin{equation}\label{eq:22}
\Phi^i(s;x,y)=\sum_{j=i}^\infty p_{ij}(x,y)s^j,\qquad i\ge1,
\end{equation}
\[
K_j(x;a,b)=G^{*j}(bx^{-1/\alpha})-G^{*j}(ax^{-1/\alpha}).
\]
\begin{theorem}\label{th:end}
Assume \eqref{eq:1} and \eqref{eq:9}. Fix $0\le a<b<\infty$ and let $\gamma(n)$ be a real sequence satisfying
\begin{equation}\label{eq:24}
\gamma(n)=o(\varphi(n)),\qquad n\to\infty.
\end{equation}
For any fixed $0<x_0<x_1<\infty$, the laws of the processes
\begin{equation}\label{eq:25}
Y_n(x)=Z(n-[x\varphi(n)+\gamma(n)],n),\qquad x_0\le x\le x_1,
\end{equation}
conditional on $\mathcal H(n;a,b)$ converge weakly in $D[x_0,x_1]$ with the Skorokhod $J_1$ topology to the law of a time-inhomogeneous Markov process $Y^{(a,b)}$ with nonincreasing integer-valued paths. Its one-dimensional distributions are given by
\begin{equation}\label{eq:26}
P(Y^{(a,b)}(x)=j)=\frac{\alpha x\mu_j}{b^\alpha-a^\alpha}K_j(x;a,b),\qquad j\ge1.
\end{equation}
For $0<x<y<\infty$ and $1\le i\le j$, its transition probabilities are
\begin{equation}\label{eq:27}
R_{ji}(x,y)=\frac{y\mu_i}{x\mu_j}p_{ij}(x,y).
\end{equation}
Set $R_{ji}(x,y)=0$ for $i>j$.
\end{theorem}
\begin{remark}
For $a=0$, $b=1$, $\gamma(n)\equiv0$ and $0<\alpha<1$ this gives a functional version of Theorem 2 of \cite{vdk}.
\end{remark}
\begin{remark}
The bounds $a,b$ affect the law on $[x_0,x_1]$ only through the initial distribution.
\end{remark}
\begin{remark}
When $\alpha=1$, $\mu_j=1$ and $\Phi(s;x,y)=xs/(y-(y-x)s)$. Expanding \eqref{eq:22} gives
\begin{equation}\label{eq:28}
R_{ji}(x,y)=\binom{j-1}{i-1}(x/y)^{i-1}(1-x/y)^{j-i}.
\end{equation}
Since $G^{*j}$ is then the gamma distribution with shape $j$ and unit scale, \eqref{eq:26} gives
\begin{equation}\label{eq:29}
P(Y^{(a,b)}(x)=j)=\frac1{b-a}\int_a^b e^{-v/x}\frac{(v/x)^{j-1}}{(j-1)!}\,dv.
\end{equation}
\end{remark}
\begin{corollary}
Suppose $\alpha=1$. Let $U$ be uniform on $[a,b]$ and let $N$ be a standard Poisson process independent of $U$. Then
\begin{equation}\label{eq:30}
\{Y^{(a,b)}(x)\}_{x_0\le x\le x_1}\overset{d}{=}\{1+N((U/x)-)\}_{x_0\le x\le x_1}.
\end{equation}
\end{corollary}
\begin{proof}
The one-dimensional laws agree by \eqref{eq:29}. For fixed $U=v>0$, the independence of the increments of $N$ implies that, given $N(v/x)=j-1$, the count at $v/y$ has the binomial law with parameters $j-1$ and $x/y$, even given additional observations after $v/x$. This law does not depend on $v$, so averaging preserves the transition probabilities \eqref{eq:28}. The left limits in \eqref{eq:30} ensure right continuity in $x$.
\end{proof}

\section{Preliminaries}
We assume \eqref{eq:1} throughout. Conditional laws are considered for those $n$ for which the conditioning event has positive probability.

\begin{lemma}\label{lem:diff}
For positive integers $k=k(n)=o(n)$,
\begin{equation}\label{eq:31}
Q_n-Q_{n+k}\sim\frac{kQ_n}{\alpha n}.
\end{equation}
\end{lemma}
\begin{proof}
By \eqref{eq:1} and \eqref{eq:2},
\begin{equation}\label{eq:32}
Q_j-Q_{j+1}=f(f_j(0))-f_j(0)=Q_j^{1+\alpha}L(Q_j)\sim\frac{Q_j}{\alpha j}.
\end{equation}
Monotonicity of $Q_n$ and \eqref{eq:5} imply
\begin{equation}\label{eq:33}
\sup_{n\le j\le n+k}|Q_j/Q_n-1|\to0.
\end{equation}
Summing \eqref{eq:32} over $n\le j<n+k$ and using \eqref{eq:33} gives \eqref{eq:31}.
\end{proof}

\begin{lemma}\label{lem:iter}
If $r\to\infty$, $m\ge0$ and $m/r\to c\in[0,\infty)$, then for fixed $\lambda>0$,
\begin{equation}\label{eq:34}
\frac{1-f_m(1-\lambda Q_r)}{Q_r}\longrightarrow\frac{\lambda}{(1+c\lambda^\alpha)^{1/\alpha}}.
\end{equation}
\end{lemma}
\begin{proof}
For $0<\varepsilon<1$ set $k_\pm=[(1\pm\varepsilon)\lambda^{-\alpha}r]$. By \eqref{eq:5}, $Q_{k_\pm}/Q_r\to\lambda(1\pm\varepsilon)^{-1/\alpha}$. Hence $Q_{k_+}<\lambda Q_r<Q_{k_-}$ for large $r$. Since $f_m$ is nondecreasing and $f_m(1-Q_k)=f_{m+k}(0)$,
\begin{equation}\label{eq:35}
Q_{m+k_+}\le1-f_m(1-\lambda Q_r)\le Q_{m+k_-}.
\end{equation}
Divide \eqref{eq:35} by $Q_r$. The bounds tend to $(c+(1\pm\varepsilon)\lambda^{-\alpha})^{-1/\alpha}$, respectively. Letting $\varepsilon\downarrow0$ gives \eqref{eq:34}.
\end{proof}

\begin{lemma}\label{lem:lines}
Let $0\le m<l<n$, $n-l\to\infty$, and suppose that
\[
(n-l)/(n-m)\longrightarrow\rho,\qquad 0<\rho<1.
\]
If the initial state has probability zero, we define the transition from $i$ by the law of the descendants of $i$ independent surviving lines. Then for every fixed $i\ge1$ and $0\le s\le1$,
\begin{equation}\label{eq:37}
E(s^{Z(l,n)}\mid Z(m,n)=i)\to F_\rho^i(s)=\left(1-\frac{1-s}{[\rho+(1-\rho)(1-s)^\alpha]^{1/\alpha}}\right)^i.
\end{equation}
\end{lemma}
\begin{proof}
Consider one of the $i$ lines that survive to generation $n$. Before conditioning, the number of its descendants in generation $l$ that have descendants in generation $n$ has generating function $f_{l-m}(1-(1-s)Q_{n-l})$. The probability of zero is
\[
f_{l-m}(1-Q_{n-l})=f_{n-m}(0)=1-Q_{n-m}.
\]
Given the number of surviving lines, their descendant trees are independent and each has the law of a tree conditioned on survival. Removing the zero outcome for each line gives
\begin{equation}\label{eq:39}
E(s^{Z(l,n)}\mid Z(m,n)=i)=\left(1-\frac{1-f_{l-m}(1-(1-s)Q_{n-l})}{Q_{n-m}}\right)^i.
\end{equation}
Since $(l-m)/(n-l)\to(1-\rho)/\rho$, Lemma~\ref{lem:iter} gives, for $0\le s<1$,
\begin{equation}\label{eq:40}
\frac{1-f_{l-m}(1-(1-s)Q_{n-l})}{Q_{n-l}}\to\frac{1-s}{[1+(1-\rho)(1-s)^\alpha/\rho]^{1/\alpha}}.
\end{equation}
Multiply \eqref{eq:40} by $Q_{n-l}/Q_{n-m}\to\rho^{-1/\alpha}$ using \eqref{eq:5} and substitute in \eqref{eq:39} to obtain \eqref{eq:37}. At $s=1$ the identity is immediate. Since $F_\rho(1)=1$, the continuity theorem for generating functions also gives convergence of the individual probabilities.
\end{proof}

All positive-degree coefficients of $F_\rho$ are strictly positive. Indeed,
\[
F_\rho'(s)=\rho\{1-(1-\rho)[1-(1-s)^\alpha]\}^{-1-1/\alpha},
\]
and $1-(1-s)^\alpha$ has nonnegative coefficients and a positive linear coefficient. For both corollaries we use the identities
\[
F_{(1-t)/(1-u)}(s)=F(s;u,t),\qquad F_{x/y}(s)=\Phi(s;x,y).
\]
\begin{linecor}\label{cor:x}
For the process in \eqref{eq:17} with $0\le u<t\le T$, substituting $\rho=(1-t)/(1-u)$ gives
\[
P(X_n(t)=j\mid X_n(u)=i)\to P_{ij}(u,t).
\]
\end{linecor}
\begin{linecor}\label{cor:y}
For the process in \eqref{eq:25} with $0<x<y$, substituting $\rho=x/y$ gives
\[
P(Y_n(x)=j\mid Y_n(y)=i)\to p_{ij}(x,y).
\]
\end{linecor}

By \eqref{eq:4} and Theorem 2.1 of \cite{jose} applied to the Laplace transform $-g'(\lambda)$ of the measure $x\,dG(x)$, the distribution $G$ has a strictly positive density on $(0,\infty)$. All its convolutions have the same property. Thus, for $0\le a<b<\infty$ and $j\ge1$,
\begin{equation}\label{eq:45}
G^{*j}(b)-G^{*j}(a)>0.
\end{equation}
When $\alpha=1$, $G^{*j}$ is the distribution function of a gamma random variable with shape $j$ and unit scale.

\begin{lemma}\label{lem:transfer}
Let $W_n$ be random elements of a complete separable metric space. Suppose $B_n\subseteq A_n$, $P(B_n)>0$ and
\[
\liminf_{n\to\infty}P(B_n\mid A_n)>0.
\]
If the laws of $W_n$ conditional on $A_n$ are tight, so are the laws conditional on $B_n$.
\end{lemma}
\begin{proof}
For every Borel set $C$,
\begin{equation}\label{eq:47}
P(W_n\in C\mid B_n)\le\frac{P(W_n\in C\mid A_n)}{P(B_n\mid A_n)}.
\end{equation}
The denominator is bounded below by some $c>0$. Given $\varepsilon>0$, take a compact set whose complement has conditional probability less than $c\varepsilon$ given $A_n$, uniformly in $n$. Apply \eqref{eq:47} to that complement.
\end{proof}
In particular, for the events in \eqref{eq:7}, with $A_n=\{Z(n)>0\}$ and $B_n=\mathcal H_n(a,b)$, the hypothesis holds for all sufficiently large $n$ since \eqref{eq:3} and \eqref{eq:45} with $j=1$ imply
\begin{equation}\label{eq:48}
P(\mathcal H_n(a,b)\mid Z(n)>0)=G_n(b)-G_n(a)\to G(b)-G(a)>0.
\end{equation}
Here, as in \eqref{eq:3}, $G_n(x)=P(Q_nZ(n)\le x\mid Z(n)>0)$.

We shall use the following criterion to establish tightness.

\paragraph{Aldous's tightness criterion \cite{ald,bill}.}
A sufficient condition for tightness of the laws of real-valued processes $W_n$ in $D[0,T]$ is that $\sup_{t\le T}|W_n(t)|$ be bounded in probability and that $W_n(\sigma_n)-W_n(\tau_n)\to0$ in probability for every pair of stopping times $\tau_n\le\sigma_n\le T$ for the natural filtration with $\sigma_n-\tau_n\le\delta_n$, where $\delta_n\downarrow0$ is deterministic.

\begin{lemma}\label{lem:surv}
Under \eqref{eq:1} and \eqref{eq:16}, with $\gamma(n)\ge0$ and $0<T<1$, the laws of the processes $X_n(t)=Z([nt+\gamma(n)],n)$ conditional on $Z(n)>0$ converge weakly in $D[0,T]$ with the $J_1$ topology to the law of a stochastically continuous Markov process $W$ starting at one with transition probabilities \eqref{eq:14}.
\end{lemma}
\begin{proof}
The finite-dimensional convergence of $W_n(t)=Z([nt],n)$ conditional on survival was established in \cite[Corollary 1.1]{kh24}. Write $P_n$ and $E_n$ for probability and expectation conditional on $Z(n)>0$. Put $k_n(t)=[nt+\gamma(n)]$. By criticality, $EZ(k,n)=EZ(k)Q_{n-k}=Q_{n-k}$, so that
\begin{equation}\label{eq:49}
E_nX_n(t)=\frac{Q_{n-k_n(t)}}{Q_n}\to(1-t)^{-1/\alpha}.
\end{equation}
Since $X_n(t)-W_n(t)$ is a nonnegative integer, \eqref{eq:49} and \eqref{eq:5} give, for each fixed $0\le t\le T$,
\[
P_n(X_n(t)\ne W_n(t))\le E_n(X_n(t)-W_n(t))=\frac{Q_{n-k_n(t)}-Q_{n-[nt]}}{Q_n}\to0.
\]
Indeed, both $Q_{n-k_n(t)}/Q_n$ and $Q_{n-[nt]}/Q_n$ tend to $(1-t)^{-1/\alpha}$. For any finite set of times $0\le t_1<\cdots<t_k\le T$, the probability that the corresponding vectors differ is bounded above by $\sum_{\nu=1}^k P_n(X_n(t_\nu)\ne W_n(t_\nu))$, which tends to zero. Consequently, $X_n$ and $W_n$ have the same limiting finite-dimensional distributions.

We next prove tightness of the laws of $X_n$ under $P_n$. By monotonicity,
\begin{equation}\label{eq:50}
P_n\left(\sup_{t\le T}X_n(t)>M\right)\le E_nX_n(T)/M.
\end{equation}
Thus the random variables $\sup_{t\le T}X_n(t)$ are bounded in probability. Let $\mathcal F_k^{(n)}=\sigma(Z(l,n),0\le l\le k)$ be the natural filtration. By the branching property and the Markov property of the reduced process, for $k\le l\le n$,
\begin{equation}\label{eq:51}
E_n(Z(l,n)\mid\mathcal F_k^{(n)})=Z(k,n)Q_{n-l}/Q_{n-k}.
\end{equation}
Let $\tau_n,\sigma_n$ be stopping times for the natural filtration of $X_n$ with
\[
0\le\tau_n\le\sigma_n\le T,\qquad \sigma_n-\tau_n\le\delta_n,\qquad\delta_n\downarrow0.
\]
Put $K=k_n(\tau_n)$, $h=[n\delta_n]+1$ and $M_n=k_n(T)$. Then $K$ is a stopping time for $(\mathcal F_k^{(n)})$. Indeed, $\{K\le k\}=\{\tau_n<(k+1-\gamma(n))/n\}$ is determined by observations through generation $k$. We have $k_n(\sigma_n)\le K+h$ and, eventually, $M_n+h\le n$. By monotonicity and \eqref{eq:51},
\[
E_n(X_n(\sigma_n)-X_n(\tau_n))\le E_n(Z(K+h,n)-Z(K,n)).
\]
Splitting the last expectation over $\{K=k\}\in\mathcal F_k^{(n)}$ yields
\[
E_n(Z(K+h,n)-Z(K,n))=\sum_{k=0}^{M_n}\left(\frac{Q_{n-k-h}}{Q_{n-k}}-1\right)E_n[Z(k,n)\mathbf{1}_{\{K=k\}}].
\]
Since $Z(K,n)\le X_n(T)$,
\begin{equation}\label{eq:52}
E_n(X_n(\sigma_n)-X_n(\tau_n))\le E_nX_n(T)\max_{0\le k\le M_n}\left(\frac{Q_{n-k-h}}{Q_{n-k}}-1\right).
\end{equation}
As $h=o(n)$ and $n-k\ge n-M_n\sim n(1-T)$, the uniform convergence theorem for regularly varying functions \cite{bgt} gives
\begin{equation}\label{eq:53}
\max_{0\le k\le M_n}|Q_{n-k-h}/Q_{n-k}-1|\to0.
\end{equation}
Now \eqref{eq:49}, \eqref{eq:52} and \eqref{eq:53}, together with Markov's inequality, verify the second condition of Aldous's criterion.

Finally, \eqref{eq:13} gives, for $0\le u<t\le T$,
\begin{equation}\label{eq:54}
P_{ii}(u,t)=\left(\frac{1-t}{1-u}\right)^i.
\end{equation}
The limit is stochastically continuous. Indeed, first restrict the number of particles to at most $M$ using \eqref{eq:50} and then use \eqref{eq:54} for $i\le M$. Tightness and finite-dimensional convergence now give the assertion by the convergence theorem for Skorokhod space \cite{bill}.
\end{proof}

\section{Proofs of the main results}
\subsection{Proof of Theorem~\ref{th:small}}
Put $m=\varphi(n)$. For fixed $\lambda>0$ choose $k=k(n,\lambda)$ so that
\begin{equation}\label{eq:55}
Q_{k+1}<1-e^{-\lambda Q_m}\le Q_k.
\end{equation}
Since $1-e^{-\lambda Q_m}\sim\lambda Q_m$, we have $k\to\infty$ and $Q_{k+1}/Q_k\to1$. Thus $Q_k\sim\lambda Q_m$. Comparing $Q_k$ with $Q_{[cm]}$ for $c$ on either side of $\lambda^{-\alpha}$ and using \eqref{eq:5} gives
\begin{equation}\label{eq:56}
k\sim\lambda^{-\alpha}m=o(n).
\end{equation}
Taking complements in \eqref{eq:55} and using monotonicity of $f_n$ and $f_n(1-Q_k)=f_{n+k}(0)$, we obtain
\begin{equation}\label{eq:57}
Q_n-Q_{n+k}\le f_n(e^{-\lambda Q_m})-f_n(0)\le Q_n-Q_{n+k+1}.
\end{equation}
By Lemma~\ref{lem:diff}, both bounds are asymptotic to $\lambda^{-\alpha}mQ_n/(\alpha n)$. Hence
\begin{equation}\label{eq:58}
\frac{\alpha n}{mQ_n}\left[f_n(e^{-\lambda Q_m})-f_n(0)\right]\to\lambda^{-\alpha}.
\end{equation}
Define measures $\nu_n$ on $[0,\infty)$ by
\[
\nu_n([0,x])=\frac{\alpha n}{mQ_n}P(0<Q_mZ(n)\le x).
\]
By \eqref{eq:58}, for every $\lambda>0$,
\begin{equation}\label{eq:60}
\int_0^\infty e^{-\lambda x}\,d\nu_n(x)\to\lambda^{-\alpha}=\frac1{\Gamma(\alpha)}\int_0^\infty e^{-\lambda x}x^{\alpha-1}\,dx.
\end{equation}
Introduce probability measures $\widehat\nu_n$ by setting
\[
d\widehat\nu_n(u)=\frac{e^{-u}}{c_n}\,d\nu_n(u),\qquad c_n=\int_0^\infty e^{-u}\,d\nu_n(u).
\]
By \eqref{eq:60}, $c_n\to1$ and for $\lambda\ge0$,
\[
\int_0^\infty e^{-\lambda u}\,d\widehat\nu_n(u)=\frac1{c_n}\int_0^\infty e^{-(1+\lambda)u}\,d\nu_n(u)\to(1+\lambda)^{-\alpha}.
\]
Consequently, $\widehat\nu_n$ converge weakly to the gamma law with density $e^{-u}u^{\alpha-1}/\Gamma(\alpha)$ on $(0,\infty)$. For $x>0$ the function $h_x(u)=e^u\mathbf{1}_{[0,x]}(u)$ is bounded on $[0,\infty)$ and continuous except at $x$, which has zero mass under the limiting law. By the mapping theorem \cite[Theorem 2.7]{bill}, the image laws converge weakly. Since they are supported on $[0,e^x]$, their first moments converge as well. Hence
\[
\nu_n([0,x])=c_n\int_{[0,x]}e^u\,d\widehat\nu_n(u)\longrightarrow\frac1{\Gamma(\alpha)}\int_0^x u^{\alpha-1}\,du=\frac{x^\alpha}{\Gamma(1+\alpha)}.
\]
Both sides vanish at $x=0$. Subtracting the values at $b$ and $a$ gives \eqref{eq:10}. \hfill$\square$

\subsection{Proof of Theorem~\ref{th:bulk}}\label{sec:two}
We first prove convergence of the one-dimensional distributions.

For $0\le t\le T$ put $m=[nt+\gamma(n)]$ and $r=n-m$. By \eqref{eq:16},
\begin{equation}\label{eq:62}
m/n\to t,\qquad r/n\to1-t.
\end{equation}
Let $\eta_1(r),\ldots,\eta_j(r)$ be independent random variables, each with the law of $Z(r)$ given $Z(r)>0$. By the branching property,
\begin{equation}\label{eq:63}
P(\mathcal H_n(a,b)\mid Z(m,n)=j)=P\left(a<Q_n\sum_{k=1}^j\eta_k(r)\le b\right).
\end{equation}
Denote this probability by
\[
H_{n,j}(t;a,b)=G_r^{*j}(bQ_r/Q_n)-G_r^{*j}(aQ_r/Q_n).
\]
By \eqref{eq:5} and \eqref{eq:62},
\[
Q_r/Q_n\to(1-t)^{-1/\alpha}.
\]
It follows from \eqref{eq:3}, convergence of the convolutions and continuity of their limits that
\begin{equation}\label{eq:66}
H_{n,j}(t;a,b)\to H_j(t;a,b).
\end{equation}
Lemma~\ref{lem:surv} gives, for $0\le t\le T$ and $j\ge1$,
\begin{equation}\label{eq:67}
P(X_n(t)=j\mid Z(n)>0)\to P_{1j}(0,t).
\end{equation}
Write $P_n^H$ for probability conditional on \eqref{eq:7}. Then
\begin{equation}\label{eq:68}
P_n^H(X_n(t)=j)=\frac{P_n(X_n(t)=j)H_{n,j}(t;a,b)}{P_n(\mathcal H_n(a,b))}.
\end{equation}
By \eqref{eq:48},
\begin{equation}\label{eq:69}
P_n(\mathcal H_n(a,b))=G_n(b)-G_n(a)\to G(b)-G(a)>0.
\end{equation}
Combining \eqref{eq:66}--\eqref{eq:69} gives
\begin{equation}\label{eq:70}
P_n^H(X_n(t)=j)\to\frac{P_{1j}(0,t)H_j(t;a,b)}{G(b)-G(a)}.
\end{equation}
To check normalization, write
\[
G_n(b)-G_n(a)=\sum_{j\ge1}P_n(X_n(t)=j)H_{n,j}(t;a,b).
\]
Pointwise convergence of the masses on a countable set to a probability law implies convergence in total variation. Thus \eqref{eq:66}, \eqref{eq:67} and $0\le H_{n,j}\le1$ allow us to pass to the limit in the sum, giving
\begin{equation}\label{eq:72}
G(b)-G(a)=\sum_{j\ge1}P_{1j}(0,t)H_j(t;a,b).
\end{equation}

We now consider the transition probabilities of $X_n$.

For $0\le u<t\le T$ and $1\le i\le j$, denote the transition probabilities of $X_n$ under $P_n$ and $P_n^H$ by $P_{ij}^{(n)}$ and $P_{ij}^{(n;a,b)}$, respectively. At $u=0$ we define transitions from $i>1$ using $i$ independent surviving lines, with the additional conditioning in \eqref{eq:7} for the second kernel. For $\mathcal F^X_{n,t}=\sigma(X_n(v),0\le v\le t)$ the branching property gives
\[
P_n(\mathcal H_n(a,b)\mid\mathcal F^X_{n,t})=H_{n,X_n(t)}(t;a,b).
\]
The process thus retains the Markov property under the additional condition. Indeed, the conditional transition probability given the past up to $u$ on $\{X_n(u)=i\}$ is
\begin{equation}\label{eq:74}
P_{ij}^{(n;a,b)}(u,t)=P_{ij}^{(n)}(u,t)\frac{H_{n,j}(t;a,b)}{H_{n,i}(u;a,b)}.
\end{equation}
By Corollary~\ref{cor:x},
\begin{equation}\label{eq:75}
P_{ij}^{(n)}(u,t)\longrightarrow P_{ij}(u,t).
\end{equation}
Using \eqref{eq:66}, \eqref{eq:74} and \eqref{eq:75}, with positivity from \eqref{eq:45}, we obtain
\begin{equation}\label{eq:76}
P_{ij}^{(n;a,b)}(u,t)\to P_{ij}(u,t)\frac{H_j(t;a,b)}{H_i(u;a,b)}=P_{ij}^{(a,b)}(u,t).
\end{equation}
As in the proof of \eqref{eq:72}, conditioning on the state at $t$ and passing to the limit gives
\begin{equation}\label{eq:77}
H_i(u;a,b)=\sum_{j=i}^\infty P_{ij}(u,t)H_j(t;a,b).
\end{equation}
Consequently,
\[
\sum_{j=i}^\infty P_{ij}^{(a,b)}(u,t)=1.
\]
For $u<t<v$, the Chapman--Kolmogorov equation for $P$ follows by taking limits in a finite sum using \eqref{eq:75}. Cancelling the factors $H_j(t;a,b)$ gives
\[
\sum_{j=i}^k P_{ij}^{(a,b)}(u,t)P_{jk}^{(a,b)}(t,v)=P_{ik}^{(a,b)}(u,v).
\]
Fix $0\le t_1<\cdots<t_k\le T$ and $1\le j_1\le\cdots\le j_k$. Set $D_n=\{X_n(t_\nu)=j_\nu,\ 1\le\nu\le k\}$. The Markov property gives
\[
P_n^H(D_n)=P_n^H(X_n(t_1)=j_1)\prod_{\nu=1}^{k-1}P_{j_\nu j_{\nu+1}}^{(n;a,b)}(t_\nu,t_{\nu+1}).
\]
By \eqref{eq:70} and \eqref{eq:76},
\[
\lim_{n\to\infty}P_n^H(D_n)=\frac{P_{1j_1}(0,t_1)H_{j_1}(t_1;a,b)}{G(b)-G(a)}\prod_{\nu=1}^{k-1}P_{j_\nu j_{\nu+1}}^{(a,b)}(t_\nu,t_{\nu+1}).
\]
Substitution of \eqref{eq:18} yields
\begin{equation}\label{eq:82}
\lim_{n\to\infty}P_n^H(D_n)=\frac{H_{j_k}(t_k;a,b)}{G(b)-G(a)}P_{1j_1}(0,t_1)\prod_{\nu=1}^{k-1}P_{j_\nu j_{\nu+1}}(t_\nu,t_{\nu+1}).
\end{equation}

It remains to establish tightness of the conditional laws.
By Lemma~\ref{lem:surv}, the laws of $X_n$ conditional on $Z(n)>0$ are tight in $D[0,T]$. By \eqref{eq:69} and Lemma~\ref{lem:transfer}, tightness also holds under \eqref{eq:7}.

The limiting distributions in \eqref{eq:82} are those of the law obtained by weighting the law of $W$ in Lemma~\ref{lem:surv} by $H_{W(T)}(T;a,b)/(G(b)-G(a))$. Indeed, append $T$ to the observation times if necessary and use \eqref{eq:77}. Absolute continuity preserves the nondecreasing paths and the absence of jumps at any fixed time. Together with tightness and \eqref{eq:82}, this proves weak convergence \cite{bill}. \hfill$\square$

\subsection{Proof of Theorem~\ref{th:end}}
We first consider the one-dimensional distributions.
For fixed $x>0$ put $r=[x\varphi(n)+\gamma(n)]$ and $m=n-r$. By \eqref{eq:9} and \eqref{eq:24},
\begin{equation}\label{eq:83}
r\sim x\varphi(n),\qquad r=o(n),\qquad m\sim n.
\end{equation}
We first show that for every fixed $j\ge1$,
\begin{equation}\label{eq:84}
P(Z(m,n)=j)\sim\frac{\Gamma(j+\alpha)}{\Gamma(\alpha)j!}\frac{rQ_n}{\alpha n}.
\end{equation}
By the branching property, each particle in generation $m$ independently leaves descendants in generation $n$ with probability $Q_r$. Hence
\begin{equation}\label{eq:85}
\sum_{j\ge1}P(Z(m,n)=j)s^j=f_m(1-(1-s)Q_r)-f_n(0).
\end{equation}
Write the right-hand side as
\begin{equation}\label{eq:86}
[f_m(1-(1-s)Q_r)-f_m(0)]-(Q_m-Q_n).
\end{equation}
Repeating the derivation of \eqref{eq:55}--\eqref{eq:58} with $(1-s)Q_r$ in place of $1-e^{-\lambda Q_m}$ and with $m$ iterations gives, for fixed $0\le s<1$,
\begin{equation}\label{eq:87}
f_m(1-(1-s)Q_r)-f_m(0)\sim\frac{rQ_m}{\alpha m}(1-s)^{-\alpha}.
\end{equation}
Indeed, the corresponding index $k$ is asymptotic to $r(1-s)^{-\alpha}=o(m)$. By Lemma~\ref{lem:diff},
\begin{equation}\label{eq:88}
Q_m-Q_n\sim\frac{rQ_m}{\alpha m}.
\end{equation}
Since $Q_m\sim Q_n$, we obtain from \eqref{eq:85}--\eqref{eq:88}
\begin{equation}\label{eq:89}
A_n(s):=\frac{\alpha n}{rQ_n}\sum_{j\ge1}P(Z(m,n)=j)s^j\to(1-s)^{-\alpha}-1.
\end{equation}
Both sides vanish at $s=0$. Also,
\begin{equation}\label{eq:90}
(1-s)^{-\alpha}-1=\sum_{j\ge1}\frac{\Gamma(j+\alpha)}{\Gamma(\alpha)j!}s^j.
\end{equation}
For fixed $0<s_0<1$, apply the continuity theorem to the probability generating functions $A_n(s_0s)/A_n(s_0)$. The denominator has a finite positive limit. Convergence of the coefficients therefore gives \eqref{eq:84}. Using \eqref{eq:20} and \eqref{eq:83}, we obtain
\begin{equation}\label{eq:91}
P(Y_n(x)=j)\sim\frac{x\mu_j}{\alpha\Gamma(\alpha)}\frac{\varphi(n)Q_n}{n}.
\end{equation}

Write $\mathcal H=\mathcal H(n;a,b)$ and $P_n^*(\cdot)=P(\cdot\mid\mathcal H)$. Arguing as in the derivation of \eqref{eq:63} gives
\[
P(\mathcal H\mid Y_n(x)=j)=G_r^{*j}(bQ_r/Q_{\varphi(n)})-G_r^{*j}(aQ_r/Q_{\varphi(n)}).
\]
Since $Q_r/Q_{\varphi(n)}\to x^{-1/\alpha}$, continuity of the limiting convolutions and \eqref{eq:3} yield
\begin{equation}\label{eq:93}
P(\mathcal H\mid Y_n(x)=j)\to K_j(x;a,b).
\end{equation}
Clearly,
\[
P_n^*(Y_n(x)=j)=\frac{P(Y_n(x)=j)}{P(\mathcal H)}P(\mathcal H\mid Y_n(x)=j).
\]
By Theorem~\ref{th:small}, \eqref{eq:91}, \eqref{eq:93} and $\Gamma(1+\alpha)=\alpha\Gamma(\alpha)$,
\begin{equation}\label{eq:95}
P_n^*(Y_n(x)=j)\to\frac{\alpha x\mu_j}{b^\alpha-a^\alpha}K_j(x;a,b).
\end{equation}
To prove that
\begin{equation}\label{eq:96}
\sum_{j\ge1}\frac{\alpha x\mu_j}{b^\alpha-a^\alpha}K_j(x;a,b)=1,
\end{equation}
we establish the identity
\begin{equation}\label{eq:97}
U(y):=\sum_{j\ge1}\mu_jG^{*j}(y)=\frac{y^\alpha}{\alpha},\qquad y\ge0.
\end{equation}
All summands are nonnegative, so we may integrate term by term to obtain
\[
\int_0^\infty e^{-\lambda y}\,dU(y)=\sum_{j\ge1}\mu_jg^j(\lambda),\qquad\lambda>0.
\]
By \eqref{eq:20} and \eqref{eq:90}, for $0\le s<1$,
\[
\sum_{j\ge1}\mu_js^j=\Gamma(\alpha)[(1-s)^{-\alpha}-1].
\]
Substitution of \eqref{eq:4} gives
\[
\int_0^\infty e^{-\lambda y}\,dU(y)=\Gamma(\alpha)\lambda^{-\alpha}=\int_0^\infty e^{-\lambda y}y^{\alpha-1}\,dy.
\]
Uniqueness of Laplace transforms proves \eqref{eq:97}. Evaluating at $bx^{-1/\alpha}$ and $ax^{-1/\alpha}$ and subtracting gives \eqref{eq:96}.

We now turn to transition probabilities and finite-dimensional distributions.
For $x<y$ and all sufficiently large $n$, the generation corresponding to $y$ in \eqref{eq:25} precedes the one corresponding to $x$. For $1\le i\le j$, put
\[
\begin{aligned}
R_{ji}^{(n)}(x,y)&=P(Y_n(y)=i\mid Y_n(x)=j),\\
R_{ji}^{(n;a,b)}(x,y)&=P_n^*(Y_n(y)=i\mid Y_n(x)=j).
\end{aligned}
\]
Whenever the conditional probabilities are defined,
\begin{equation}\label{eq:101}
P(\mathcal H\mid Y_n(x)=j,Y_n(y)=i)=P(\mathcal H\mid Y_n(x)=j).
\end{equation}
Indeed, by the Markov property of the reduced process in the original time direction, given $Y_n(x)$ the conditional probability of $\mathcal H$, which depends on $Z(n,n)=Z(n)$, is independent of the earlier state $Y_n(y)$.

Put $A=\{Y_n(x)=j\}$ and $B=\{Y_n(y)=i\}$, and use juxtaposition for intersections of events. If $P(A\mathcal H)>0$ and $P(AB)>0$, \eqref{eq:101} gives
\begin{equation}\label{eq:102}
\begin{aligned}
R_{ji}^{(n;a,b)}(x,y)
&=\frac{P(AB\mathcal H)}{P(A\mathcal H)}
=\frac{P(\mathcal H\mid AB)P(B\mid A)}{P(\mathcal H\mid A)}\\
&=P(B\mid A)=R_{ji}^{(n)}(x,y).
\end{aligned}
\end{equation}
If $P(AB)=0$ and $P(A\mathcal H)>0$, both transition probabilities in \eqref{eq:102} vanish.

Let $D=\bigcap_{\nu=1}^k\{Y_n(u_\nu)=j_\nu\}$ with $x_0\le u_1<\cdots<u_k<x$. In the original time direction, $B$ concerns the past of the reduced process relative to the generation corresponding to $x$, whereas $D\cap\mathcal H$ concerns its future. Thus, for $P(A\cap D\cap\mathcal H)>0$, conditional independence gives
\[
P_n^*(B\mid A\cap D)
=\frac{P(B\cap D\cap\mathcal H\mid A)}{P(D\cap\mathcal H\mid A)}
=P(B\mid A)=R_{ji}^{(n)}(x,y).
\]
This establishes the Markov property of $Y_n$ under $P_n^*$. Furthermore,
\begin{equation}\label{eq:103}
R_{ji}^{(n)}(x,y)=\frac{P(Y_n(y)=i)}{P(Y_n(x)=j)}P(Y_n(x)=j\mid Y_n(y)=i).
\end{equation}
By \eqref{eq:91},
\begin{equation}\label{eq:104}
\frac{P(Y_n(y)=i)}{P(Y_n(x)=j)}\to\frac{y\mu_i}{x\mu_j}.
\end{equation}
By Corollary~\ref{cor:y},
\begin{equation}\label{eq:105}
P(Y_n(x)=j\mid Y_n(y)=i)\to p_{ij}(x,y).
\end{equation}
Combining \eqref{eq:102}--\eqref{eq:105} yields
\begin{equation}\label{eq:106}
R_{ji}^{(n;a,b)}(x,y)\to\frac{y\mu_i}{x\mu_j}p_{ij}(x,y)=R_{ji}(x,y).
\end{equation}
Only finitely many states are accessible from $j$. Passing to the limit in the normalization and Chapman--Kolmogorov equations, we get
\begin{equation}\label{eq:107}
\sum_{i=1}^jR_{ji}(x,y)=1,
\end{equation}
\[
R_{jk}(x,z)=\sum_{i=k}^j R_{ji}(x,y)R_{ik}(y,z),\qquad x<y<z,\quad1\le k\le j.
\]
Let $x_0\le u_1<\cdots<u_k\le x_1$, $j_1\ge\cdots\ge j_k\ge1$ and $D_n^*=\{Y_n(u_\nu)=j_\nu,\ 1\le\nu\le k\}$. By \eqref{eq:102} and the Markov property,
\[
P_n^*(D_n^*)=P_n^*(Y_n(u_1)=j_1)\prod_{\nu=1}^{k-1}R_{j_\nu j_{\nu+1}}^{(n)}(u_\nu,u_{\nu+1}).
\]
It follows from \eqref{eq:95} and \eqref{eq:106} that
\begin{equation}\label{eq:110}
\lim_{n\to\infty}P_n^*(D_n^*)=\frac{\alpha u_1\mu_{j_1}K_{j_1}(u_1;a,b)}{b^\alpha-a^\alpha}\prod_{\nu=1}^{k-1}R_{j_\nu j_{\nu+1}}(u_\nu,u_{\nu+1}).
\end{equation}
The limiting probabilities sum to one by \eqref{eq:96} and \eqref{eq:107}. This proves finite-dimensional convergence.

We verify Aldous's criterion directly under $P_n^*$. Since $\sup_{x_0\le x\le x_1}Y_n(x)=Y_n(x_0)$, \eqref{eq:95} and \eqref{eq:96} imply
\begin{equation}\label{eq:111}
\lim_{M\to\infty}\limsup_{n\to\infty}P_n^*(Y_n(x_0)>M)=0.
\end{equation}
Let $x_0\le x_n\le y_n\le x_1$ with $y_n-x_n\to0$. Passing to a subsequence, assume $x_n,y_n\to x>0$. The derivation of \eqref{eq:84}--\eqref{eq:91} uses only $r\sim x\varphi(n)$, which still holds when $x$ is replaced by $x_n$ or $y_n$. Hence for each fixed $j\ge1$,
\begin{equation}\label{eq:112}
\frac{P(Y_n(y_n)=j)}{P(Y_n(x_n)=j)}\to1.
\end{equation}
Put $r_n=[x_n\varphi(n)+\gamma(n)]$ and $s_n=[y_n\varphi(n)+\gamma(n)]$. Since $r_n/s_n\to1$, \eqref{eq:51}, regular variation and the integer-valued increments give
\begin{equation}\label{eq:113}
P(Y_n(x_n)>j\mid Y_n(y_n)=j)\le j\left(\frac{Q_{r_n}}{Q_{s_n}}-1\right)\to0.
\end{equation}
For $r_n=s_n$ the probability is zero. By \eqref{eq:103}, \eqref{eq:112} and \eqref{eq:113}, $R_{jj}^{(n)}(x_n,y_n)\to1$. Every convergent subsequence of the pairs gives the same limit. Compactness therefore implies that for fixed $M$ and any deterministic $\delta_n\downarrow0$,
\begin{equation}\label{eq:114}
d_n(M):=\max_{1\le j\le M}\ \sup_{x_0\le x\le y\le x_1,\ y-x\le\delta_n}(1-R_{jj}^{(n)}(x,y))\to0.
\end{equation}
Here $R_{jj}^{(n)}(x,x)=1$. For all sufficiently large $n$, states $1,\ldots,M$ have positive probabilities throughout the interval, by the same subsequence argument applied to \eqref{eq:91} and \eqref{eq:93}.

Let $\tau_n\le\sigma_n$ be stopping times for the natural filtration $(\mathcal F^Y_{n,x})$ of $Y_n$, taking values in $[x_0,x_1]$ with $\sigma_n-\tau_n\le\delta_n$. Put $v_n(t)=\min(t+\delta_n,x_1)$. By monotonicity,
\[
Y_n(\tau_n)\ge Y_n(\sigma_n)\ge Y_n(v_n(\tau_n)).
\]
For fixed $n$, a finite vector of integer-valued observations determines the entire path of $Y_n$. Thus $\mathcal F^Y_{n,x_1}$ is generated by a countable partition. The stopping time $\tau_n$ is constant on each atom and takes at most countably many values.

Since $\{\tau_n=t\}\in\mathcal F^Y_{n,t}$, the Markov property, \eqref{eq:102} and \eqref{eq:114} give, for $1\le j\le M$,
\[
\begin{aligned}
&P_n^*(Y_n(v_n(\tau_n))<j,\,Y_n(\tau_n)=j)\\
&\quad=\sum_t P_n^*(\tau_n=t,Y_n(t)=j)
\bigl(1-R_{jj}^{(n)}(t,v_n(t))\bigr)\\
&\quad\le d_n(M)P_n^*(Y_n(\tau_n)=j),
\end{aligned}
\]
where the sum is over the possible values of $\tau_n$. Summing over $j$ and using $Y_n(\tau_n)\le Y_n(x_0)$, we obtain
\[
P_n^*(Y_n(\sigma_n)\ne Y_n(\tau_n))\le P_n^*(Y_n(x_0)>M)+d_n(M).
\]
Letting first $n$ and then $M$ tend to infinity, we obtain the second condition of Aldous's criterion from \eqref{eq:114} and \eqref{eq:111}. Thus the conditional laws are tight.

Equations \eqref{eq:21}, \eqref{eq:22} and \eqref{eq:27} give
\begin{equation}\label{eq:115}
R_{jj}(x,y)=(x/y)^{j-1},\qquad 0<x<y.
\end{equation}
Write $Y=Y^{(a,b)}$. By \eqref{eq:115}, for $x_0\le x<y\le x_1$,
\[
P(Y(y)\ne Y(x))
=E\left[1-\left(\frac{x}{y}\right)^{Y(x)-1}\right].
\]
Since $Y(x)\le Y(x_0)$ almost surely and $x/y\ge x_0/(x_0+\delta)$ whenever $y-x\le\delta$, we obtain
\[
\sup_{\substack{x_0\le x<y\le x_1\\ y-x\le\delta}}
P(Y(y)\ne Y(x))
\le E\left[1-\left(\frac{x_0}{x_0+\delta}\right)^{Y(x_0)-1}\right].
\]
By \eqref{eq:96}, $Y(x_0)$ is finite almost surely. The right-hand side tends to zero by dominated convergence as $\delta\downarrow0$. This proves uniform stochastic continuity on $[x_0,x_1]$. Together with finite-dimensional convergence in \eqref{eq:110} and tightness, this proves weak convergence in $D[x_0,x_1]$ with the Skorokhod $J_1$ topology \cite{bill}. \hfill$\square$

\section*{Acknowledgment}
The author used ChatGPT (OpenAI) in discussions of mathematical arguments, in editing the manuscript, and in preparing its English version. The author takes full responsibility for the mathematical content of the paper.

\end{document}